\documentclass[10pt,letterpaper]{article}
\usepackage[top=0.85in,left=0.6in,footskip=0.75in,marginparwidth=2in]{geometry}

\usepackage[utf8]{inputenc}

\usepackage{cite}
\usepackage{amssymb}
\usepackage{amsmath}
\usepackage{nameref,hyperref}

\usepackage[right]{lineno}

\usepackage{microtype}
\DisableLigatures[f]{encoding = *, family = * }

\raggedright
\usepackage{changepage}

\usepackage[aboveskip=1pt,labelfont=bf,labelsep=period,singlelinecheck=off]{caption}

\makeatletter
\renewcommand{\@biblabel}[1]{\quad#1.}
\makeatother

\usepackage{lastpage,fancyhdr,graphicx}
\usepackage{epstopdf}
\fancyheadoffset[L]{.25in}
\fancyfootoffset[L]{.25in}

\usepackage{color}

\definecolor{Gray}{gray}{.25}

\usepackage{graphicx}

\usepackage{sidecap}

\usepackage{wrapfig}
\usepackage[pscoord]{eso-pic}
\usepackage[fulladjust]{marginnote}
\usepackage[authoryear,longnamesfirst]{natbib}
\usepackage{amsthm}
\usepackage{tikz}
\usetikzlibrary{shapes,decorations,calc,fit,positioning}
\usetikzlibrary{decorations.pathmorphing}
\tikzset{
    auto,node distance =1 cm and 1 cm,semithick,
    state/.style ={ellipse, draw, minimum width = 0.7 cm}
}
\reversemarginpar
\theoremstyle{definition}
\newtheorem{definition}{Definition}
\newtheorem{theorem}{Theorem}
\newtheorem{proposition}{Proposition}
\newtheorem{corollary}{Corollary}

\newtheorem{remark}{Remark}
\newtheorem{question}{Question}
\begin{document}

\begin{flushleft}
{\Large
\textbf\newline{Algebraic Positive Definiteness and Pressing Sequences}
}
\newline
\\
Joshua Cooper\textsuperscript{1},
Declan Liming\textsuperscript{1,*},
Hays Whitlatch\textsuperscript{2}
\\
\bigskip
\it{1} University of South Carolina, 1501 Pendleton St, Columbia, 29208, SC, United States of America
\\
\it{2} Gonzaga University, 502 E Boone Ave, Spokane, 99258, WA, United States of America
\\
\bigskip
* dliming@email.sc.edu

\end{flushleft}

\section*{Abstract}
We generalize the pressing operation on bicolored graphs over $\mathbb{F}_2$ to graphs whose vertex and edge colors are drawn from an arbitrary field $\mathbb{F}$ and ask: Which field-colored graphs possess successful pressing sequences, and how much do they depend on the assigned colors?  This framework allows a purely algebraic way of studying positive definiteness, since we show that the adjacency matrices of these ``$\mathbb{F}$-graphs'' can be characterized via Cholesky factorization, $LDL$ decomposition, and Sylvester's criterion.  We introduce a family of universal graphs from which all successfully pressable $\mathbb{F}_q$-graphs can be constructed and enumerate colorings that admit a prescribed successful pressing sequence, subject to restrictions on the permitted edge colors.  We then introduce the notion of \emph{edge indifference} to describe when the set of successful pressing sequences is independent of the nonzero edge colors.  While every simple graph is edge indifferent over $\mathbb{F}_2$, no nonempty simple graph is edge indifferent over $\mathbb{F}_q$ for $q>3$.  Over $\mathbb{F}_3$, we show that paths and stars are edge indifferent, whereas graphs containing cycles are not.  We also establish a sufficient condition for individual successful pressing sequences to be edge indifferent over $\mathbb{F}_3$.

\bigskip
\textbf{Mathematics Subject Classification:}15B48, 05C50, 15B33, 15A23\\
\textbf{Keywords: }Pressing sequences, Finite fields, Cholesky decomposition, Positive definite matrices, Edge indifference


\section{Introduction}\label{1} 
The pressing operation on vertex-colored graphs has its origins in computational biology, specifically in the study of genome rearrangements and the problem of sorting signed permutations by reversals (see \cite{hannenhalli1999transforming, bergeron2005very}). Subsequent work has investigated combinatorial and algebraic properties of successful pressing sequences (see \cite{bixby2015proving, cooper2019uniquely, cooper2020new}). Over $\mathbb{F}_2$, pressing sequences provide a combinatorial interpretation of Gaussian elimination and are closely related to Cholesky decomposition (see \cite{cooper2016successful}).  In this paper, we generalize the pressing operation to graphs whose vertex and edge colors are drawn from an arbitrary field $\mathbb{F}$, and explore how the choice of field influences the behavior of the pressing operation.

Building on previous work on successful pressing sequences and positive definite matrices over finite fields -- for example, by \cite{cooper2024positive,guillot2025positivity} -- we establish relationships between successful pressing sequences, Cholesky decompositions, and positive definiteness over arbitrary fields.  Using these relationships, we introduce a family of universal graphs that characterize the structure of $\mathbb{F}_q$-graphs admitting successful pressing sequences of a given length. We then consider the problem of counting colorings that admit a prescribed successful pressing sequence, showing that restrictions on permitted edge colors do not affect the number of corresponding vertex colorings.

Finally, we investigate the extent to which successful pressing sequences depend on the colors of the edges. We introduce the notion of \emph{edge indifference} to describe when reassigning nonzero edge colors while keeping vertex colors fixed preserves the set of successful pressing sequences.  While every simple graph is edge indifferent over $\mathbb{F}_2$, no nonempty graph is edge indifferent over $\mathbb{F}_q$ for $q>3$. Thus, $\mathbb{F}_3$ is of particular interest, as edge indifference depends non-trivially on the structure of the underlying graph.  We show that paths and stars are edge indifferent over $\mathbb{F}_3$, while graphs containing cycles are not, and establish a sufficient condition for individual successful pressing sequences to be edge indifferent.  We ask the natural question of characterizing those graphs which are edge indifferent over $\mathbb{F}_3$: are they exactly the acyclic graphs, or a proper subfamily thereof?

Throughout this paper, we write $[n]=\{1,\ldots,n\}$, write $\binom{S}{k}$ for the $k$-element subsets of a set $S$, and denote the power set of a set $S$ by $\mathcal{P}(S)$. Vectors are denoted by boldface letters, with their components denoted by the corresponding unbolded letters, subscripted by appropriate indices.

\section{Definitions and Cholesky Decomposition}\label{2}

\begin{definition}
    An \emph{$\mathbb{F}$-graph} is a symmetric map $G:V \times V \rightarrow\mathbb{F}$, where $V$ is a set whose elements are called vertices and $\mathbb{F}$ is a field.  We write $V(G):=V$. For $e = \{v,w\} \in \binom{V}{2}$, we write $G(e)$ to mean $G(v,w)$, and for $v \in V$, we will sometimes write $G(v)$ to mean $G(v,v)$.  The value $G(x)$ is sometimes called the \emph{color} of $x$, whether $x$ is an edge or a vertex.
    
    For any ordering $\sigma=(v_1, \ldots, v_n)$ of the vertices, let $A_\sigma(G)$ denote the matrix whose $(i,j)$-entry is $G(v_i, v_j)$.  We call $A_\sigma(G)$ the \emph{adjacency matrix} of $G$ with respect to the ordering $\sigma$.
\end{definition}

\begin{definition}
    For $t \in \mathbb{F}$, we say that $t$ is \emph{square} if $t = s^2$ for some $s \in \mathbb{F}$, and $t$ is \emph{positive} if it is square and nonzero.  We also refer to a vertex $v$ or a pair of distinct vertices $v,w$ as square, positive, or negative if $G(v)$ or $G(v,w)$, respectively, has the corresponding property. For $a \in \mathbb{F}$, we write $a > 0$ if $a$ is positive, $a \geq  0$ if $a$ is square, $a < 0$ if $a$ is not a square, and $a \leq 0$ if $a$ is not positive. We denote $\mathbb{F}^{\times2}=\{a\in \mathbb{F}\mid a>0\}$.
\end{definition}

\begin{definition}
    Let $G$ be  an \emph{$\mathbb{F}$-graph} and let $v\in V(G)$ be a positive vertex.  The operation of  \emph{pressing} $v$ produces an $\mathbb{F}$-graph $G_{(v)}$ with vertex set $V(G)$, defined by  $G_{(v)}(x,y) = G(x,y)-G(x,v)G(y,v)/G(v)$ for all $x,y \in V(G)$.  Note that $G_{(v)}(v,x) = 0$ for every $x\in V(G)$. For a sequence $v_1, v_2, \ldots, v_i$, we write $G_{(v_1, v_2, \ldots, v_i)}$ for the graph obtained by pressing $v_1$, then $v_2$, and so one, through $v_i$. 
\end{definition}

Pressing a vertex $v$ of an $\mathbb{F}$-graph is equivalent to using the $(v,v)$-entry of its adjacency matrix as a pivot in Gaussian elimination, followed by zeroing out the $v$-th row.  Thus, each press reduces the rank by exactly one.  When an $\mathbb{F}$-graph is equipped with a vertex ordering, we will freely move between the graph and its adjacency matrix, using whichever representation is more convenient.

\begin{definition}
    A sequence $v_1,\ldots,v_t$ of vertices of an $\mathbb{F}$-graph $G$ is a {\em pressing sequence} if $v_1$ is positive, and for all $1<i\leq t$,  $v_{i}$ is positive in $G_{(v_1, v_2, \ldots, v_{i-1})}$.  A pressing sequence is {\em successful} if pressing its vertices in order results in the zero graph, in which every edge and vertex has color zero.  Throughout, we use $\sigma$ to denote a pressing sequence known to be successful, and $\varsigma$ to denote a pressing sequence not known to be successful. A graph admitting no pressing sequence is {\em unpressable}.
\end{definition}
Below we exhibit these concepts with an example $\mathbb{F}_3$-graph. Vertices' colors are depicted using dashed, single, or double outlines for $0$, $1$, and $2$ respectively. Edge labels are displayed similarly, but edges of color zero are not drawn. We take the pressing sequence $\varsigma=(v_1,v_4,v_2)$ and confirm that it is successful. 
If instead $G(v_2,v_3)=1$, the pressing sequence $\sigma=(v_1,v_4,v_2,v_3)$ is known to be successful, as it presses every vertex.
\begin{center}
\begin{tikzpicture}[
    v/.style={circle, draw, thick, minimum size=9mm,
              inner sep=1pt, font=\small},
    el/.style={fill=white, inner sep=1.5pt, font=\scriptsize}
]

\node[v, thick] (v1) at (-5,1)   {$1$};
\node[v, dashed, thick] (v2) at (-2,1)   {$2$};
\node[v, double, thick] (v3) at (-2,-2)   {$3$};
\node[v, double, thick] (v4) at (-5,-2)   {$4$};
\node[v, dashed, thick] (v1') at (2,1)   {$1$};
\node[v, double, thick] (v2') at (5,1)   {$2$};
\node[v, double, thick] (v3') at (5,-2)   {$3$};
\node[v, thick] (v4') at (2,-2)   {$4$};

\draw[thick] (v1) --  (v2);
\draw[double, thick] (v1) --  (v4);
\draw[thick] (v2) --  (v4);
\draw[double,thick] (v2) --  (v3);
\draw[double,thick] (v3) --  (v4);
\draw[->] (-1,-0.5) --node[el,pos=.50,sloped,below] {$G_{(v_1)}$} (1,-0.5);

\draw[double, thick] (v2') --  (v3');
\draw[double, thick] (v3') --  (v4');
\draw[double, thick] (v2') --  (v4');

\node[v, dashed, thick] (v1'') at (-5,-4.5)   {$1$};
\node[v, thick] (v2'') at (-2,-4.5)   {$2$};
\node[v, thick] (v3'') at (-2,-7.5)   {$3$};
\node[v, dashed, thick] (v4'') at (-5,-7.5)   {$4$};
\node[v, dashed, thick] (v1''') at (2,-4.5)   {$1$};
\node[v, dashed, thick] (v2''') at (5,-4.5)   {$2$};
\node[v, dashed, thick] (v3''') at (5,-7.5)   {$3$};
\node[v, dashed, thick] (v4''') at (2,-7.5)   {$4$};
\draw[thick] (v2'') --  (v3'');

\draw[->] (1,-2) --node[el,pos=.50,sloped,below] {$G_{(v_1,v_4)}$} (-1,-4);
\draw[->] (-1,-6) --node[el,pos=.50,sloped,below] {$G_{(v_1,v_4,v_2)}$} (1,-6);

\end{tikzpicture}
\end{center}

When we refer to the graph-theoretic properties, such as connectivity, of an $\mathbb{F}$-graph $G$, we are referring to the {\em support graph} $G^\ast = (V,E)$, where $E = \{e \in \binom{V}{2} : G(e) \neq 0\}$. 

\begin{definition}
    A symmetric matrix $M\in\mathbb{F}^{n\times n}$ is \emph{positive definite} if there exists a full-rank upper triangular matrix $U$ so that $M=U^TU$.
\end{definition} 

Note that, in the literature (see \cite{cooper2024positive}) positive definite is defined differently, i.e., via an equivalent condition given below.  Here, we adopt the convention of \cite{guillot2025positivity}.  It is also worth noting that this definition disagrees with the standard definition when the field is $\mathbb{C}$ (due to the lack of a conjugation operation), though we are principally interested in finite fields here, so this is not a problem for present purposes.  (See the final ``Open Problems'' section below for a few comments regarding this issue.)  The following three results are stronger forms of statements which appear in \cite{cooper2024positive}, which is strengthen results from \cite{cooper2016successful}.

\begin{proposition}\label{prop: full rank pos def}
    Let $G$ be an $\mathbb{F}$-graph with $V(G)=[n]$ and adjacency matrix $M=A_{id}(G)$ of rank $n$, and, for each $k\in[n]$, let $M_k$ denote its leading principal $k\times k$ submatrix. $M$ is positive definite iff $\det(M_k)$ is positive for every $k$.
\end{proposition}

\begin{proof}
    If $M$ is positive definite, we may write $M=U^TU$ where the diagonal entries of the upper triangular matrix $U$ are $(d_1,\dots,d_n)$. Letting $U_k$ be the leading principal $k\times k$ submatrix of $U$, we have $M_k=U_k^TU_k$ by block multiplication, so that
    \begin{center}
    $
    \det(M_k)=\det(U_k)^2=\prod_{j=1}^kd_j^2
    $
    \end{center}
    which is positive as it is the product of positive elements.

    Conversely, suppose $M$ is a full-rank symmetric matrix so that $\det(M_k)$ is positive for every $k\in[n]$.  When $k=1$, let $U_1$ be the $1\times1$ matrix whose only entry is a square root of $M_{11}$.  Then  $M_1=U_1^TU_1$.  We proceed by induction on $k$, showing that each principal submatrix $M_{k+1}$ admits a factorization $M_{k+1}=U_{k+1}^TU_{k+1}$, where $U_{k+1}$ is an upper triangular matrix, and $U_{k}$ is the leading principal $k\times k$ submatrix of $U_{k+1}$.

    Assume the statement is true for $k$.  Then,
    \begin{center}
   $M_{k+1}$=
$\begin{bmatrix}   
 M_k & \mathbf{v} \\        
 \mathbf{v}^T & a           
\end{bmatrix}=\begin{bmatrix}   
 I_k & \mathbf{0}_k \\        
 \mathbf{v}^T M_k^{-1} & 1           
\end{bmatrix}\begin{bmatrix}   
 M_k & \mathbf{0}_k \\        
 \mathbf{0}_k^T & a-\mathbf{v}^TM_k^{-1}\mathbf{v} 
\end{bmatrix}\begin{bmatrix}   
 I_k & M_k^{-1}\mathbf{v} \\        
 \mathbf{0}_k^T & 1           
\end{bmatrix}.$ 
\end{center}
Thus, $\det(M_{k+1})=\det(M_k)(a-\mathbf{v}^TM_k^{-1}\mathbf{v})$, so $a-\mathbf{v}^TM_k^{-1}\mathbf{v}$ is the positive value $\det(M_{k+1})/\det(M_k)$, and it has a nonzero square root $b$. Define
\begin{center}
   $U_{k+1}$=
$\begin{bmatrix}   
 U_k & U_k^{-T}\mathbf{v} \\        
 \mathbf{0}_k^T & b           
\end{bmatrix}$ 
\end{center}
where $U_k$ satisfies $M_k=U_k^TU_k$, obtained from the induction hypothesis. Then it is straightforward to check that $U_{k+1}^TU_{k+1}=M_{k+1}$ since
$$
\mathbf{v}^TU_k^{-1}U_k^{-T}\mathbf{v}+b^2=\mathbf{v}^T M_k^{-1}\mathbf{v}+\frac{\det(M_{k+1})}{\det(M_k)}=a,
$$
and $U_k$ is the leading principal submatrix of $U_{k+1}$.
\end{proof}

A triangular matrix is \emph{unit triangular} if its diagonal consists of all ones.

\begin{corollary}\label{cor: full rank equivalence}
    Let $G$ be an $\mathbb{F}$-graph with $V(G)=[n]$ and adjacency matrix $M=A_{id}(G)$ of full rank. Then the following are equivalent:
    \begin{enumerate}
        \item $(1,\dots,n)$ is a (successful) pressing sequence of $G$
        \item $M=U^TU$ for some upper triangular matrix $U$ (i.e., $M$ is positive definite).
        \item $M=U^TDU$ for some unit upper triangular matrix $U$ and diagonal matrix $D$ whose nonzero entries are positive.
        \item All leading principal minors of $M$ are positive.
    \end{enumerate}
\end{corollary}

\begin{proof}
    First we show that $(1)$ is equivalent to $(2)$. If $(1,\dots,n)$ is a successful pressing sequence of $G$, then since pressing is Gaussian elimination if we ignore the zeroing out of the pivot row. Since $(1,\dots,n)$ presses every vertex, the result of this elimination is $I_n$. Thus, there is some sequence of column-addition elementary matrices $E_1,\dots, E_t$ so that, taking $U_0=\prod_{j=1}^tE_j$, we have $U_0^TMU_0=I$ and $M=U_0^{-T}U_0$, and since the $E_j$ are upper triangular, so is $U:=U^{-1}$. On the other hand, if $M=U^TU$ with $U$ upper triangular and full rank, then $U$ can be transformed into an invertible diagonal matrix $D$ by a sequence of column elimination operations, represented by upper triangular $E_1,\dot,E_t$ into a diagonal matrix $D$ by a sequence of column elimination operations, represented by upper triangular $E_1,\dots, E_t$, into a diagonal matrix. Furthermore, the $E_i$ are column-adding operations only, which proceed on an upper triangular matrix $U$ by adding columns $1$ through $n$ in order. Thus, there is some partition $t=t_1+\dots+t_n$ into positive integers so that $E_r$ adds column $i$ to another column if $\sum_{j<i}t_j<r\leq\sum_{J\leq t}t_j$ (defining $t_0=0$ for convenience). Thus,
        $$        \Biggr(\prod_{j=1}^tE_j^T\Biggl)M\Biggr(\prod_{j=1}^tE_j\Biggl)=\Biggr(\prod_{j=1}^tE_j^T\Biggl)U^TU\Biggr(\prod_{j=1}^tE_j\Biggl)=D^TD=D^2
        $$

    Thus, performing Gaussian elimination on $M$ transforms it into $D^2$, and performing pressing (self destructive Gaussian elimination) with the same sequence of pivots results in the all zeros matrix, or the zero graph. Since the pivots used are the diagonal elements of $D^2$, they are positive (since $D$ is invertible), so $(1,\dots,n)$ is a successful pressing sequence of $G$.\\
    Note that in the above proof, letting

        $$
        U'=D^{-1}\Biggr(\prod_{j=1}^tE_j^{-1}\Biggl)
        $$

    gives $M=(U')^TD^2U'$ where $U'$ is unit upper triangular. On the other hand, the diagonal entries of $U$ are square roots of the corresponding entries of $D':=D^2$, and we may take $U=\sqrt{D'}U'$. This gives us that $(2)$ is equivalent to $(3)$.\\
    Finally, we show that $(1)$ is equivalent to $(4)$. Since $(1)\iff (2)$, by Proposition \ref{prop: full rank pos def} we have $(2)\iff(4)$, and recover $(1)\iff(4)$.
\end{proof}

The following result generalizes Proposition \ref{prop: full rank pos def} to ``semidefiniteness''.  While a version of this statement for $\mathbb{F}_2$ appears in \cite{cooper2016successful}, Property 4 here corrects a minor misstatement in that previous work.

\begin{theorem}\label{thm:Chol Decomps}
    For an $\mathbb{F}-$graph $G$ with $V(G)=[n]$ and adjacency matrix $M=A_{id}(G)$ of rank $k$, the following are equivalent:
    \begin{enumerate}
        \item $(1,2,\dots,k)$ is a successful pressing sequence of $G$.
        \item $M=UU^T$ for some upper triangular matrix $U$ whose last $n-k$ rows are zero.
        \item $M=U^TDU$ where $U$ is unit upper triangular and $D$ is a diagonal matrix with $d_i>0$ for $i\leq k$ and $d_i=0$ for $i>k$.
        \item The first $k$ leading principal minors of $M$ are positive and all leading principal submatrices of $M$ have rank at most $k$.     
        \end{enumerate}
\end{theorem}

\begin{proof}
Let $M$ be a symmetric matrix of rank $k$, and let $M_j$ denote its $j\times j$ leading principal submatrix. Then, condition $(1)$ is equivalent to the following two conditions 
\begin{itemize}
    \item[(a)] $M_k$ has rank $k$ and admits $(1,2,\dots,k)$ as a successful pressing sequence, and 
    \item[(b)] each of the last $n-k$ rows of $M$ are linear combinations of the first $k$ rows.
\end{itemize}

By Corollary \ref{cor: full rank equivalence}, condition $(a)$ is equivalent to each of the following:
\begin{itemize}
    \item[(i)] There exists an upper triangular matrix $U_k$ such that $M_k = U^T_kU_k$.
    \item[(ii)] There exists a unit upper triangular matrix $U'_k$ and diagonal matrix $D_k$ with positive diagonal entries such that $M_k = (U'_k)^TD_kU'_k$.
    \item[(iii)] All leading principal minors of $M_k$ are positive.
\end{itemize}
In the presence of condition $(b)$, condition $(iii)$ is equivalent to condition $(4)$. Now write $M$ in block form:
$$M=\begin{bmatrix}   
 M_k & N \\        
 N^T & P           
\end{bmatrix}.$$
Condition $(b)$ is equivalent to the existence of an $(n-k)\times k$ matrix $R$ such that $RM_k=N^T$ and $RN=P$. Since $M_k$ is invertible, we have $R=N^TM_k^{-1}$, and hence

$$P=N^TM_k^{-1}N.
$$ 
By condition $(i)$, $M_k=U_k^TU_k$, so  $$P=N^TU_k^{-1}U_k^{-T}N.
$$
Thus, defining
$$
U=
\left[ 
\begin{array}{cc}
 U_k & U_k^{-T}N \\        
 O_{(n-k)\times k} & O_{(n-k) \times (n-k)}           
\end{array}
\right]
$$
where $O_{s,t}$ denotes the $s \times t$ all-zeros matrix.  We obtain $M=U^TU$, where the last $n-k$ rows of $U$ are zero, establishing property $(2)$. 

Conversely, suppose that $M=U^TU$, where
$$
U=
\left[ 
\begin{array}{cc}
 U_k & B \\        
 O_{(n-k)\times k} & O_{(n-k)\times (n-k)}           
\end{array}\right].
$$
By block multiplication, $M_k=U_k^TU_k$, $N=U_k^TB$, and $P=B^TB$. 
Since $U_k$ is invertible, $B=U_k^{-T}N$, and consequently $P=N^TU_k^{-1}U_k^{-T}N=N^TM_k^{-1}N$. Taking $R=N^TM_k^{-1}$, we have $RM_k=N^T$ and $RN=P$, which establishes condition $(b)$. Thus, properties $(1)$ and $(2)$ are equivalent.

Finally, we argue that $(2)$ and $(3)$ are equivalent. Suppose $M=U^TU$ where $U_{ii}$ is nonzero for $i\in[k]$ and rows $k+1$ through $n$ of $U$ are zero. Then we may take $d_i=U_{ii}^2$ for each $i$, and $U'$ is $U$ with its $i$-th row divided by $U_{ii}$ for $i\leq k$; then $M=(U')^TDU'$ where $D=\text{diag}(d_1,\dots,d_n)$. Conversely, if $M=U_0^TDU_0$, then taking $U:=\sqrt{D}U_0$ (square roots chosen arbitrarily if ambiguous), we have $M=U^TU$.
\end{proof}

\begin{definition}
    A {\em Gram matrix} in $\mathbb{F}^{n \times n}$ is a matrix $M$ obtained from a collection of vectors $\mathbf{v}_1,\ldots,\mathbf{v}_n \in \mathbb{F}^k$, for some positive integer $k$, by setting $M_{ij} = \mathbf{v}_i \cdot \mathbf{v}_j$. We refer to the vectors $\mathbf{v}_1,\ldots,\mathbf{v}_n$ as the \emph{generating vectors} of $M$.
    
    We define the {\em universal $\mathbb{F}_q$-graph of rank $k$}, denoted by $U(q;k)$, to be the $\mathbb{F}_q$-graph whose adjacency matrix is the Gram matrix generated by the collection of all vectors in $\mathbb{F}_q^k$.
\end{definition}

\begin{definition}
    For an $\mathbb{F}$-graph $G$ on $n$ vertices $V$ and a vector $\mathbf{c} \in \mathbb{N}^V$, write $G^\mathbf{c}$ for the $\mathbb{F}$-graph with $c_\mathbf{v}$ copies of vertex $\mathbf{v}$ for each $\mathbf{v}$, with an edge between a copy of $\mathbf{v}$ and a copy of $\mathbf{w}$ of label $G(\mathbf{v},\mathbf{w})$ for each $(\mathbf{v},\mathbf{w}) \in V \times V$ (including the case of $\mathbf{v}=\mathbf{w}$).
\end{definition}

The following Corollary extends a statement from \cite{cooper2024positive} characterizing positive (semi)definiteness in terms of Gram matrices, giving a version which is true even if the associated matrix is not full rank.

\begin{corollary}
    An $\mathbb{F}_q$-graph has a successful pressing sequence of length $k$ iff it is isomorphic to $U(q;k)^\mathbf{c}$ for some $\mathbf{c} \in \mathbb{N}^{\mathbb{F}_q^k}$ so that, for each $j \in [k]$, $c_\mathbf{v} > 0$ for some $\mathbf{v} \in \mathbb{F}_q^k$ with $v_j \neq 0$ and $v_{j'} = 0$ for $j' > j$. 
\end{corollary}

\begin{proof}
    By Theorem \ref{thm:Chol Decomps}, having a length-$k$ successful pressing sequence is equivalent to the adjacency matrix $A$ being expressible as $A=U^TU$ for some upper-triangular matrix $U$ of rank $k$ whose last $n-k$ rows are $0$.  However, it has no effect to replace $U$ with $U'$ in this equation, where $U'$ is the $k \times n$ matrix consisting simply the first $k$ rows of $U$.  Furthermore, the equation $A=U'^T U'$ can be interpreted to mean that $A$ is the Gram matrix of the $k$-dimensional columns of $U'$.  Let $f(v)$ be the column of $U'$ corresponding to vertex $v$.  Since $U$, and therefore $U'$, has rank $k$, the diagonal entries are nonzero, so we may select $x_j$, $j = 1,\ldots,k$, to be the vertex label of $j$-th column of $U'$.  Since the matrix
    $$
    \left [ \; f(x_1) \; \cdots \; f(x_k) \; \right ]
    $$
    is upper-triangular and rank $k$, the vectors $f(x_j)$ yield the claimed $c_\mathbf{v}$ for each $j$.  The rest of the $f(x)$ for vertices $x$ are drawn from the vectors $\mathbb{F}_q^k$, giving the remaining coordinates of $\mathbf{c}$.
\end{proof}

We now proceed to give an example of the universal $\mathbb{F}_3$ graph of rank $2$.  As before, vertices of color $0$, $1$, and $2$ have dashed, single, and double outlines respectively, and edge colors are represented similarly, but edges of color $0$ are not drawn.

\begin{center}
\begin{tikzpicture}[
    v/.style={circle, draw, thick, minimum size=9mm,
              inner sep=1pt, font=\small},
    el/.style={fill=white, inner sep=1.5pt, font=\scriptsize}
]

\node[v, thick] (v1) at (0:3)   {$(1,0)$};
\node[v, double, thick] (v2) at (45:3)  {$(1,1)$};
\node[v, thick] (v3) at (90:3)  {$(0,1)$};
\node[v, double, thick] (v4) at (135:3) {$(2,1)$};
\node[v, thick] (v5) at (180:3) {$(2,0)$};
\node[v, double, thick] (v6) at (225:3) {$(2,2)$};
\node[v, thick] (v7) at (270:3) {$(0,2)$};
\node[v, double, thick] (v8) at (315:3) {$(1,2)$};
\node[v, dashed, thick] (v0) at (-5,0)  {$(0,0)$};

\draw[thick] (v1) --   (v2);
\draw[double, thick] (v1) --   (v4);
\draw[double, thick] (v1) --   (v5);
\draw[double, thick] (v1) --   (v6);
\draw[thick] (v1) --   (v8);

\draw[thick] (v2) --   (v3);
\draw[double, thick] (v2) --  (v5);
\draw[thick] (v2) --   (v6);
\draw[double, thick] (v2) --  (v7);

\draw[thick] (v3) --  (v4);
\draw[double, thick] (v3) --  (v6);
\draw[double, thick] (v3) --  (v7);
\draw[double, thick] (v3) --  (v8);

\draw[thick] (v4) --  (v5);
\draw[double, thick] (v4) --  (v7);
\draw[thick] (v4) --  (v8);

\draw[thick] (v5) --   (v6);
\draw[double, thick] (v5) --   (v8);

\draw[thick] (v6) --  (v7);

\draw[thick] (v7) --  (v8);
\end{tikzpicture}
\end{center}

Choosing a vector $\mathbf{c}$ that selects $(1,0)$ with multiplicity $2$ and $(1,1)$ with multiplicity $1$ yields an $\mathbb{F}_3$-graph that has three vertices.  The two copies of $(1,0)$ have color $1$, while the copy of $(1,1)$ has color $2$.  All three edges have color $1$, since 
$$
(1,0)\cdot(1,0)=1\qquad \textrm{and}\qquad (1,0)\cdot (1,1)=1\quad \textrm{in }\mathbb{F}_3.
$$

\begin{center}
\begin{tikzpicture}[
    v/.style={circle, draw, thick, minimum size=9mm,
              inner sep=1pt, font=\small},
    el/.style={fill=white, inner sep=2pt, font=\small}
]
    \node[v, thick] (v1) at (0,0) {$1$};
    \node[v, thick] (v2) at (3,0) {$1$};
    \node[v,double, thick] (v3) at (1.5,2.3) {$2$};

    \draw[thick] (v1) -- (v2);
    \draw[thick] (v1) -- (v3);
    \draw[thick] (v2) -- (v3);
\end{tikzpicture}
\end{center}

As an example application of this characterization, we fully describe the $\mathbb F_3$-graphs that admit a successful pressing sequence of length exactly $1$. In particular, the following remark describes the structure that such a graph must have.

\begin{remark}
    An $\mathbb{F}_3$-graph $G$ admits a successful pressing sequence of length exactly $1$ if and only if it has the following form, possibly together with arbitrarily many isolated vertices of color $0$.
    \begin{enumerate}
        \item $G^*=K_n$ for some $n$;
        \item $G(v)=1$ for all $v\in V(G)$,
        \item $V(G)$ can be decomposed into disjoint sets $A$ and $B$, with $B$ possibly empty, such that the graph induced by the edges colored $2$ form the complete bipartite graph $K_{A,B}$ (and the graph induced by the edges colored $1$ are $K_A \cup K_B$).
    \end{enumerate}
\end{remark}

\section{Enumeration of Pressable Colorings}\label{3}

\begin{proposition}\label{prop:Choose Edge Labels}
    Let $n\geq 1$, let $\sigma$ be a permutation of $n$, and let $\varphi: \binom{[n]}{2}\to\mathcal{P}(\mathbb{F}_q)$.  The number of $\mathbb{F}_q$-graphs $G$ on vertex set $[n]$ for which $\sigma$ is a successful pressing sequence and $G(e) \in \varphi(e)$ for every $e \in \binom{[n]}{2}$  is 
    $$
    \left\vert\mathbb{F}_q^{\times2}\right\vert^n\prod_{e \in\binom{[n]}{2}}|\varphi(e)|
    $$
\end{proposition}

\begin{proof}
   Suppose $n=1$. There is one vertex and no edges.  Since the vertex must be positive, there are exactly $\left\vert\mathbb{F}_q^{\times2}\right\vert$ choices for its color.  This agrees with the claimed expression, since the product over the empty set is $1$. We proceed by induction.
   
   Assume the proposition holds for $n$, and consider the vertex set $[n+1]$. Let $\sigma$ be a permutation of $[n+1]$ and fix $\varphi:\binom{n+1}{2}\to\mathcal{P}(\mathbb{F}_q)$. By relabeling the vertices, and correspondingly reindexing $\varphi$, we may assume that $\sigma(1)=n+1.$
    We first choose the value of $G(n+1, n+1)$ and the values of $G(j,n+1)=G(n+1,j)$, for each $j \in [n]$.  Since $n+1$ is the first vertex in the sequence, $G(n+1,n+1)$ must be positive, and the colors $G(j,n+1)$ are arbitrary elements of $\phi(\{j,n+1\})$.  Thus, there are
    $$
    \left\vert\mathbb{F}_q^{\times2}\right\vert\prod_{j=1}^n|\varphi(\{j,n+1\})|
    $$
    possible choices for these values.
    
    Let $\sigma'$ be the permutation of $[n]$ obtained by deleting $n+1$ from $\sigma$.  For each $e=\{i,j\}\in \binom{[n]}{2}$, define 
    $$
    \varphi'(e):=\left\{a-\frac{G(v_{n+1},v_i)G(v_{n+1},v_j)}{G(v_{n+1},v_{n+1})} \; {\Big \vert} \; a\in \varphi(e)\right\}
    $$
    Thus, by the induction hypothesis, the number of $\mathbb{F}_q$-graphs $H$ on $[n]$ that admit $\sigma'$ as a successful pressing sequence and satisfy $H(e)\in\varphi'(e)$ for every $e \in\binom{[n]}{2}$ is  
    $$
   \left\vert\mathbb{F}_q^{\times2}\right\vert^n\prod_{e\in\binom{[n]}{2}}|\varphi'(e)|.
    $$
    For each choice of $G(n+1,n+1)$ and the values of $G(j,n+1)=G(n+1,j)$ for $j\in[n]$, the function $\varphi'$ is uniquely determined.  Moreover, $|\varphi'(e)|=|\varphi(e)|$ for every $e\in\binom{[n]}{2}$.  Each graph $H$ counted by the induction hypothesis uniquely determines a graph $G$, since the transformation from $\varphi$ to $\varphi'$ is invertible. Conversely, every graph $G$ counted in the proposition arises from exactly one such choice. Therefore, the total number of $\mathbb{F}_q$-graphs that admit $\sigma$ as a successful pressing sequence and satisfy $G(e)\in\varphi(e)$ for every $e\in\binom{[n+1]}{2}$ is
    $$
    \left\vert\mathbb{F}_q^{\times2}\right\vert\left[\prod_{j=1}^n|\varphi(e_{n+1,j})|\right] \left\vert\mathbb{F}_q^{\times2}\right\vert^n\prod_{e\in\binom{[n]}{2}}|\varphi'(e)|
    =\left\vert\mathbb{F}_q^{\times2}\right\vert^{n+1}\prod_{e\in\binom{[n+1]}{2}}|\varphi(e)|
    $$
    This proves there are at exactly this many such $\mathbb{F}_q$-graphs.
\end{proof}
Observe that the above proof shows that the color of the first vertex in a successful pressing sequence may be assigned any positive element, independently of the permitted edge colors.  Thus, we have the following corollary which will be useful below.

\begin{corollary}\label{cor:Prescribed Initial Values}
    Let $\Gamma$ be a simple graph on $n$ vertices containing
    an edge $\{v_1,v_2\}$, and let
    $\sigma=(v_1,\ldots,v_n)$ be an ordering of its vertices.
    Suppose $a,b,c\in\mathbb{F}_q$, with $b\neq 0$, satisfy
    $a>0$ and $c-\frac{b^2}{a}>0$.
    Then there exists an $\mathbb{F}_q$-graph $G$ with
    $G^*=\Gamma$ such that
    $$
    G(v_1)=a,\qquad G(v_2)=c,\qquad G(v_1,v_2)=b,
    $$
    and $\sigma$ is a successful pressing sequence of $G$.
\end{corollary}

\section{Edge Indifference}\label{4}

\begin{definition}
    Let $G$ be an $\mathbb{F}_q$-graph, and let $\sigma$ be a successful pressing sequence of $G$. We say that $\sigma$ is \emph{edge indifferent} (with respect to $G$) if $\sigma$ remains a successful pressing sequence under every reassignment of the edge colors that preserves the support graph $G^*$.
\end{definition}

\begin{definition}
    Let $\Gamma$ be a simple undirected graph with a function $c : V(\Gamma) \rightarrow \mathbb{F}_q$ assigning a color to each vertex. We say that $(\Gamma,c)$ is \emph{edge indifferent} over $\mathbb{F}_q$ if any two $\mathbb{F}_q$-graphs $G$ and $G'$ satisfying $G^* = G'^* = \Gamma$ and $G(x,x) = G'(x,x) = c(x)$ for all $x \in V(\Gamma)$ have identical sets of successful pressing sequences. We say that $\Gamma$ is \emph{edge indifferent} over $\mathbb{F}_q$ if $(\Gamma,c)$ is edge indifferent for every function $c : V(\Gamma) \rightarrow \mathbb{F}_q$.
\end{definition}
Observe that over $\mathbb{F}_2$, an edge belongs to the support graph if and only if it has color $1$. Thus, the support graph uniquely determines all edge colors, and consequently every simple graph is edge indifferent over $\mathbb{F}_2$.

\begin{proposition}\label{prop: Edge Different for Large q}
    If $q>3$, then no simple graph $\Gamma$ containing at least one edge is edge indifferent over $\mathbb{F}_q$.
\end{proposition}

\begin{proof}
    First, consider $\mathbb{F}_{2^{k}}$, where $k > 1$, and let $\Gamma$ be a simple graph containing at least one edge. Choose an edge of $\Gamma$, say $\{v_1,v_2\}$.  We will construct two $\mathbb{F}_{2^k}$-graphs $G$ and $G'$ with the same vertex colors and with support graphs $G^*=\Gamma=G'^*$, but with different sets of pressing sequences.

    Choose $a,b\in\mathbb{F}_{2^k}^{\times}$ with $a\neq b$, and assign
    $G(v_1)=G(v_2)=a$ and $G(v_1,v_2)=b$. Since $b\neq \pm a$ (note that characteristic $2$ implies $a=-a$), after pressing $v_1$ we have
    $$
    G_{(v_1)}(v_2)=a-\frac{b^2}{a}\neq 0.
    $$
    In particular, $G_{(v_1)}(v_2)>0$, since every nonzero element of $\mathbb{F}_{2^k}$ is positive due to $\mathbb{F}_{2^k}^\times$ being cyclic of odd order. By Corollary \ref{cor:Prescribed Initial Values}, we can choose the remaining edge colors so that $G$ admits a successful pressing sequence $\sigma$ beginning with $v_1,v_2$.  Let $G'$ be the $\mathbb{F}_{2^k}$-graph obtained from $G$ by changing only the color $G(v_1,v_2)$ from $b$ to $a$. Then $G'_{(v_1)}(v_2)=a-\frac{a^2}{a}=0$ and therefore $\sigma$ is not a pressing sequence on $G'$, and $\Gamma$ is not edge indifferent.

    Now, let $q=p$ for a prime $p>3$.  Choose an edge $\{v_1, v_2\}$ of $\Gamma$. We first show that there exists $x\in \mathbb{F}_{p}^\times$ such that $x^2-3\leq 0$ and $x \neq 0$.  Indeed, choose any nonzero $x_0$, and, if $x_i^2 - 3 > 0$, then recursively choose $x_{i+1}$ such that $x_{i+1}^2=x_i^2-3$.  Since $3$ generates the additive group of $\mathbb{F}_{p}$, we have $x^2_i=3$ for some $x_i$ in the sequence.  Then $x_{i}^2-3$ is not positive and $x_i \neq 0$.
    
    Choose $x$ so that $x^2-3\leq 0$ and $x \neq 0$. By Corollary \ref{cor:Prescribed Initial Values}, there exists an $\mathbb{F}_p$-graph $G$ with $G^*=\Gamma$ admitting a successful pressing sequence $\sigma$ beginning with $v_1,v_2$, such that $G(v_1)=1$, $G(v_2)=x^2+1$, and  $G(v_1,v_2)=1$.
    Let $G'$ be obtained from $G$ by changing only the edge color $G(v_1,v_2)$ from $1$ to $2$. Then $G'_{(v_1)}(v_2)=x^2+1-4=x^2-3\leq 0$.
    Thus, $\sigma$ is not a pressing sequence for $G'$, and $\Gamma$ is not edge indifferent.

    In \cite{elia2019problem}, it is shown that, for $p$ an odd prime and $k$ a positive integer, if we define
        $$
        d_{p^k}=
        \begin{cases}
                \frac{p^k-1}{4},\hspace{.1 in}&\text{if }p\equiv 1\text{ mod 4}\\
                \frac{p^k-(-1)^k}{4},\hspace{.1 in}&\text{if }p\equiv3 \text{ mod 4},
        \end{cases}
        $$
    then, every (nonzero) square can be written as a sum of two squares in $d_{p^k}-1$ ways and the sum of a square and non-square in $p^k-1-2d_{p^k}$ ways. Notice, that for $p>3$ and $k\geq2$ or for $p=3$ and $k\geq 3$, these counts guarantee the existence of nonzero $a,b,c \in \mathbb{F}_{p^k}$ and a non-square $n$ such that $a^2+b^2=c^2+n$.  By Corollary \ref{cor:Prescribed Initial Values} there exists an $\mathbb{F}_{p^k}$-graph $G$ with $G^*=\Gamma$ admitting a successful pressing sequence $\sigma$ beginning with $v_1,v_2$, such that $G(v_1)=1$, $G(v_2)=a^2+b^2$, and $G(v_1, v_2)=a$.  Indeed, after pressing $v_1$, the color of $v_2$ is $b^2>0$.  Let $G'$ be obtained from $G$ by changing only the edge color $G(v_1,v_2)$ from $a$ to $c$. Then  $G'_{(v_1)}(v_2)=a^2+b^2-c^2=n \leq 0$.
    It follows that $\sigma$ is not a pressing sequence of $G'$ and therefore $\Gamma$ is not edge indifferent.
    
    Finally, consider $\mathbb{F}_9$.  Since $2=-1$ is a square in $\mathbb{F}_9$, choose $c\in \mathbb{F}_9^\times$ such that $c^2=2$.  By Corollary \ref{cor:Prescribed Initial Values} there exists an $\mathbb{F}_9$-graph $G$ with $G^*=\Gamma$ admitting a successful pressing sequence $\sigma$ beginning with $v_1,v_2$, such that $G(v_1)=1=G(v_1,v_2)$ and $G(v_2)=2$. Let $G'$ be obtained from  $G$ by only changing the edge color $G(v_1, v_2)$ from $1$ to $c$.  Then $G'_{(v_1)}(v_2)=2-c^2=0$, and therefore $\sigma$ is not a pressing sequence of $G'$ and $\Gamma$ is not edge indifferent. 
\end{proof}

\begin{proposition}\label{prop: No Edge Indifferent Cycles}
    No simple graph $\Gamma$ with a cycle is edge indifferent over $\mathbb{F}_3$.
\end{proposition}

\begin{proof}
    Let $\Gamma$ be a simple graph on $n$ vertices containing a cycle, and let $C$ be a shortest cycle in $\Gamma$. Observe that $C$ has no chords.
    
    By Proposition \ref{prop:Choose Edge Labels}, we can construct an $\mathbb{F}_3$-graph $G$ with $G^*=\Gamma$ and a successful pressing sequence $\sigma$ that first presses the vertices of $C$ in cyclic order, followed by the remaining vertices.  By relabeling, we may assume the vertices of $G$ are $[n]$, $\sigma=\textrm{id}$ and $C=(\{1,2,\ldots, k\}, \{\{i,i+1\}\pmod{k}\mid i\in [k]\})$.  Since $C$ has no chords, and pressing a vertex creates a nonzero edge between each pair of its previously nonadjacent neighbors, pressing $1,2,\ldots, k-3$ in order reduces $C$ to a triangle.  That is, $\left(G_{(1,2,\ldots, k-3)}\right)^*[\{k-2, k-1, k\}]$ is a triangle.  Let $G'$ be the $\mathbb{F}_3$-graph that differs from $G$ only in the color of edge $\{k-1, k\}$.  Specifically, let $G'(k-1, k)=-G(k-1, k)$.  The $(G')^*=\Gamma$ and $(1,2,\ldots, k-3)$ is a pressing sequence in $G'$.  Then $G_{(1,2,\ldots, k-2)}(k-1,k)=0$ xor $G'_{(1,2,\ldots, k-2)}(k-1,k)=0$.  Consequently, when we press $k-1$, the color of vertex $k$ changes by $1$ in one graph and by $0$ in the other. Since $k$ is positively colored in $G_{(1,2,\ldots,k-1)}$, it cannot be positively colored in $G'_{(1,2,\ldots,k-1)}$.  Thus, $\sigma$ is a successful pressing sequence of $G$ but not of $G'$. Therefore, $\Gamma$ is not edge indifferent over $\mathbb{F}_3$.
\end{proof}

\begin{proposition}\label{prop: Path Edge Indifferent}
    Path graphs are edge indifferent over $\mathbb{F}_3$.
\end{proposition}

\begin{proof}
    First, observe that pressing a path always yields a path together with some isolated zero-color vertices, over any $\mathbb{F}_q$. Pressing a leaf removes its incident edge without creating any new edges. Pressing an interior vertex removes its two incident edges and creates a new nonzero edge between its neighbors. Thus, the support graph of any partially pressed path graph is a disjoint union of paths and isolated vertices.
    
    Since $1^2=2^2=1$ over $\mathbb{F}_3$, pressing a vertex in an $\mathbb{F}_3$ graph decrements its neighbors' colors by exactly $1$, regardless of the nonzero colors of the edges incident to it.

    Suppose that $\sigma=(v_1,\ldots,v_k)$ is a successful pressing sequence of $G$, and $G'$ is an arbitrary edge-recoloring of $G$ with the same support graph. Since the vertex colors are initially identical, the observations above imply inductively that they remain identical after each press in $\sigma$. In particular, $G_{(v_1,\ldots,v_{i-1})}(v_i)=G'_{(v_1,\ldots,v_{i-1})}(v_i)$ for every $i\in[k]$.  Thus, each vertex in $\sigma$ is positive when pressed in $G'$. It follows that $\sigma$ is a successful pressing sequence of $G'$, and the path is edge indifferent.
\end{proof} 

\begin{corollary}
    Every disjoint union of paths is edge indifferent over $\mathbb{F}_3$.
\end{corollary}

\begin{remark}
     The preceding proposition tells us that the rank of a successfully pressable $\mathbb{F}_3$-graph whose support graph is a path is determined solely by its vertex colors. In fact, the assumption of successful pressability can be dropped. Additionally, since pressing a vertex of a path on at least two vertices reduces the number of edges by exactly one, any successfully pressable $\mathbb{F}_q$-graph whose support graph is a path on $n$ vertices has rank either $n$ or $n-1$, depending on whether the last remaining vertex has positive color or zero color after having pressed the first $n-1$ vertices.
\end{remark}

Additionally, Proposition \ref{prop: Path Edge Indifferent} can be strengthened to the following.

\begin{proposition}\label{prop: Special Sigma Indifferent}
    Let $G$ be an $\mathbb{F}_3$-graph and let $\sigma$ be a successful pressing sequence of $G$. If no vertex in $\sigma$ lies on a triangle at the time it is pressed, then $\sigma$ is edge indifferent.
\end{proposition}

\begin{proof}
    Observe that pressing a vertex that does not lie on a triangle removes all of its incident edges and creates a nonzero edge between each pair of its neighbors.  Thus, the resulting support graph is independent of the edge colors.
    Let $\sigma=(v_1, v_2, \ldots, v_k)$ be a successful pressing sequence satisfying that, for each $0\leq i\leq k$, the induced neighborhood of $v_{i+1}$ in $G_{(v_1, v_2, \ldots, v_{i})}$  is edgeless (where for convenience $G_\emptyset=G$). Let $G'$ be obtained from $G$ by reassigning its nonzero edge colors arbitrarily.  
    We proceed by induction on $i$, showing that $(v_1, v_2, \ldots, v_i)$ is a pressing sequence on $G'$ and $G_{(v_1, v_2, \ldots, v_{i})}$ and $G'_{(v_1, v_2, \ldots, v_{i})}$ have identical support graphs and vertex colors.  Observe that the claim holds when $i=0$ by construction, and suppose the claim holds for some $0\leq i<k$.  Since $v_{i+1}$ is positive in $G_{(v_1, v_2, \ldots, v_{i})}$, it is also positive in $G'_{(v_1, v_2, \ldots, v_{i})}$.  Furthermore, since $\left(G_{(v_1, v_2, \ldots, v_{i})}\right)^*=\left(G'_{(v_1, v_2, \ldots, v_{i})}\right)^*$, the induced neighborhood of $v_{i+1}$ is edgeless in both graphs.  Thus, $\left(G_{(v_1, v_2, \ldots, v_{i+1})}\right)^*=\left(G'_{(v_1, v_2, \ldots, v_{i+1})}\right)^*$ and since pressing a vertex in an $\mathbb{F}_3$-graph decrements its neighbors' colors by exactly $1$, the resulting graphs have identical vertex colors.  Thus, $G'_{(v_1, v_2, \ldots, v_{k})}=G_{(v_1, v_2, \ldots, v_{k})}$, which is the zero graph.  Therefore $\sigma$ is edge indifferent.
\end{proof}

\begin{remark}
    The previous proposition extends to all finite fields if we consider a weakening of edge indifference,  which we call \emph{sign indifference}, where the permitted reassignments of edge colors satisfy $G'(e)=\pm G(e)$ for every edge $e$. 
\end{remark}

Note that Proposition \ref{prop: Special Sigma Indifferent} gives a sufficient, but not necessary, condition for $\sigma$ to be edge indifferent. We illustrate this with the following example of a $\mathbb{F}_3$-graph.  As before, the vertex colors are represented by the multiplicity of their outlines, whereas the edges are drawn oscillating to indicate only that their colors are nonzero.  For any assignment of nonzero edge colors,  both $(1,2,3,4,5,6,7)$ and $(1,5,6,7,2,3,4)$ are successful pressing sequences and therefore edge indifferent. However, $(1,2,5,3,6,4,7)$  is successful for some assignments of nonzero edge colors but not for others.  For example, it is not a pressing sequence when every edge is colored $2$, but it is successful when the edge between $1$ and $2$ is colored $1$ and the remaining edges are colored $2$.

\begin{center}
\begin{tikzpicture}[
    v/.style={circle, draw, thick, minimum size=9mm,
              inner sep=1pt, font=\small},
    el/.style={fill=white, inner sep=1.5pt, font=\scriptsize}
]
\node[v, thick] (v1) at (0,1)   {$1$};
\node[v, double, thick] (v2) at (-1,0)   {$2$};
\node[v, double, thick] (v3) at (-3,0)   {$3$};
\node[v, double, thick] (v4) at (-5,0)   {$4$};
\node[v, double, thick] (v5) at (1,0)   {$5$};
\node[v, double, thick] (v6) at (3,0)   {$6$};
\node[v, double, thick] (v7) at (5,0)   {$7$};

\draw[thick, decorate, decoration={snake, amplitude=1pt, segment length=2pt}] (v1) --  (v2);
\draw[thick, decorate, decoration={snake, amplitude=1pt, segment length=2pt}] (v1) --  (v5);
\draw[thick, decorate, decoration={snake, amplitude=1pt, segment length=2pt}] (v2) --  (v5);
\draw[thick, decorate, decoration={snake, amplitude=1pt, segment length=2pt}] (v2) --  (v3);
\draw[thick, decorate, decoration={snake, amplitude=1pt, segment length=2pt}] (v4) --  (v3);
\draw[thick, decorate, decoration={snake, amplitude=1pt, segment length=2pt}] (v5) --  (v6);
\draw[thick, decorate, decoration={snake, amplitude=1pt, segment length=2pt}] (v6) --  (v7);
\end{tikzpicture}
\end{center}

\begin{proposition} \label{prop: Star Edge Indifferent}
    Star graphs are edge indifferent over $\mathbb{F}_3$.
\end{proposition}

\begin{proof}
    Let $G$ be an $\mathbb{F}_3$-graph whose support graph is a star with central vertex $c$, and let $\sigma$ be a successful pressing sequence of $G$. Let $G'$ be obtained from $G$ by reassigning its nonzero edge colors. If $c$ does not appear in $\sigma$, then $\sigma$ presses only leaves and is edge indifferent by Proposition \ref{prop: Special Sigma Indifferent}.  Otherwise, decompose $\sigma=(\sigma_1, c, \sigma_2, \sigma_3)$, where $\sigma_1$ consists of the leaves pressed before $c$, $\sigma_2$ consists of the vertices pressed after $c$ while the support graph still contains edges, and $\sigma_3$ consists of the remaining vertices pressed once the support graph is edgeless.  We allow that any of the subsequences $\sigma_1$, $\sigma_2$, and $\sigma_3$ may be empty.
    
    Since pressing a leaf does not affect the colors of the other leaves, every vertex in $\sigma_1$ must initially have color $1$ and retains this color until it is pressed.  Thus, $\sigma_1$ is a pressing sequence of $G'$.  Furthermore, each press in $\sigma_1$ decrements the color of $c$ by exactly $1$, regardless of the color of its incident edge.  Hence, $G'_{(\sigma_1)}(c)=G_{(\sigma_1)}(c)=G(c)=1$ and so $c$ can be pressed next in $G'$.
    
    Immediately before pressing $c$, the support graphs of $G_{(\sigma_1)}$ and $G'_{(\sigma_1)}$ both consist of a star together with isolated zero-colored vertices.  Since pressing $c$ creates a nonzero edge between each pair of its neighbors, the support graphs of $G_{(\sigma_1,c)}$ and $G'_{(\sigma_1,c)}$ are both complete graphs on the remaining neighbors of $c$ together with some isolated zero-colored vertices.  Moreover, since pressing $c$ decrements the colors of each of its neighbors by exactly $1$, $G_{(\sigma_1,c)}$ and $G'_{(\sigma_1,c)}$ have identical vertex colors.

    If $\left\vert N_{G_{(\sigma_1)}}(c)\right\vert\leq 1$, then $\sigma_2$ is empty.  If $\left\vert N_{G_{(\sigma_1)}}(c)\right\vert=2$, then $\sigma_2$ consists of exactly one vertex, since $\sigma$ is a successful pressing sequence and pressing either vertex in $N_{G_{(\sigma_1)}}(c)$ after pressing $c$ would yield an edgeless graph.  Since $G_{(\sigma_1,c)}$ and $G'_{(\sigma_1,c)}$ have identical vertex colors, $\sigma_2$ can be pressed in both graphs. In either case, the resulting graphs are edgeless and have identical vertex colors.

    Now suppose $\left\vert N_{G_{(\sigma_1)}}(c)\right\vert\geq 3$.  For each $x \in N_{G_{(\sigma_1)}}(c)$, let $a_x=G_{(\sigma_1)}(x,c)$, and observe that $a_x^2=1$.  For any two distinct vertices $x,y \in N_{G_{(\sigma_1)}}(c)$, we have $G_{(\sigma_1)}(x,y)=-a_xa_y$.  Let $v$ be the first vertex in $\sigma_2$.  Since $G_{(\sigma_1,c)}$ and $G'_{(\sigma_1,c)}$ have identical vertex colors, $v$ is positive in both graphs.  For any two distinct vertices  $x,y\in N_{G_{(\sigma_1)}}(c)\setminus\{v\}$, we have
    $$G_{(\sigma_1, c,v)}(x,y) 
    = -a_xa_y-(-a_xa_v)(-a_ya_v) 
    = -a_xa_y-a_xa_ya_v^2  
    = -2a_xa_y        
    = a_xa_y $$
    Thus, pressing $v$ again yields a graph whose support is a complete graph corresponding to the unpressed vertices and some isolated zero-colored vertices.  The same argument applies to $G'$.  Moreover, since $N_{G_{(\sigma_1,c)}}(v)=N_{G'_{(\sigma_1,c)}}(v)$, then
    $G_{(\sigma_1,c,v)}$ and $G'_{(\sigma_1,c,v)}$ have identical vertex colors.

    Since $(G_{(\sigma_1,c,v)})^*$ and therefore $(G'_{(\sigma_1,c,v)})^*$ contain at least one edge, then $ \sigma_2$ consists of at least two vertices.  Let $v'$ be the vertex in $\sigma_2$ that succeeds $v$.  Once again, $v'$ is positive in both graphs.  For any two distinct vertices $x,y \in N_{G_{(\sigma_1)}}(c)\setminus\{v,v'\}$, we have 
    $$G_{(\sigma_1,c,v,v')}(x,y)=a_xa_y-(a_xa_{v'})(a_ya_{v'})=0.$$
    The same argument applies to $G'$.  Thus, both $G_{(\sigma_1,c,v,v')}$ and $G'_{(\sigma_1,c,v,v')}$ are edgeless graphs and have identical vertex colors.

    Finally, since $\sigma_3$ is a successful pressing sequence on $G_{(\sigma_1,c,\sigma_2)}$, it must also be successful on $G'_{(\sigma_1,c,\sigma_2)}$.  Therefore, $\sigma$ is a successful pressing sequence on $G'$, and hence, $\sigma$ is edge indifferent.  Since the choice of $\sigma$ was arbitrary, star graphs are edge indifferent over $\mathbb{F}_3$.
\end{proof}

\section{Open Problems}

Despite some amount of effort, we have yet to find an acyclic graph which is not edge-indifferent over $\mathbb{F}_3$, having checked every tree up to at least $8$ vertices.  Thus, we ask the following.

\begin{question}
    Are all acyclic graphs edge indifferent over $\mathbb{F}_3$?
\end{question}

Next, we ask if there is an extension or variant of the above theory that better analogizes (semi)definiteness over $\mathbb{C}$.  In particular, there are some fields which admit a involutory automorphism similar to conjugation.  For example:
\begin{enumerate}
    \item In finite fields $\mathbb{F}_{q^2}$ of square order, the map $x \mapsto x^q$
    \item In functions fields $\mathbf{F}(x)$, the map $x \mapsto -x$ and the map $x \mapsto 1/x$
    \item In quadratic number fields $\mathbf{Q}[\sqrt{d}]$ with squarefree $d \neq 1$, the map $a+b\sqrt{d} \mapsto a - b \sqrt{d}$
\end{enumerate}
Thus, the following open-ended question is natural:

\begin{question}
    Is there an algebraic theory of positive definiteness over general fields, if the definition of a matrix $M$ being positive definite is changed to $M=U^*U$ for some upper-triangular invertible matrix $U$, where $U^*$ denotes the transpose of the matrix obtained from $U$ by applying an involutory field automorphism elementwise?
\end{question}

\section{Declaration of generative AI and AI-assisted technologies in the manuscript preparation process}

During the preparation of this work the authors used ChatGPT 5 to write software for exploring the topic via computational experimentation, and ChatGPT 6 to aide in production of tikz diagrams. After using these tools/services, the authors reviewed and edited the content as needed and take full responsibility for the content of the published article.


\bibliographystyle{cas-model2-names}

\bibliography{cas-refs}

\end{document}